\documentclass[preprint,12pt]{elsarticle}

\usepackage{amssymb}
\usepackage{amsthm}
\usepackage{amsmath}
\usepackage{graphicx,color}
\usepackage{hyperref}
\usepackage{a4wide}
\usepackage{enumerate}

\newtheorem{lemma}{Lemma}[section]
\newtheorem{theorem}{Theorem}[section]

\newtheorem{definition}{Definition}[section]
\newtheorem{remark}{Remark}[section]

\begin{document}

\makeatletter
   \def\ps@pprintTitle{%
     \let\@oddhead\@empty\let\@evenhead\@empty
     \def\@oddfoot{\reset@font\hfil\thepage\hfil}%
     \let\@evenfoot\@oddfoot}
   \makeatother

\begin{frontmatter}

\title{On Enforcing Numbers of Finite Groups\tnoteref{t1}}
\tnotetext[t1]{To appear in \textit{The American Mathematical Monthly}.}
\author{Angsuman Das}
\ead{angsuman.maths@presiuniv.ac.in}

\address{Department of Mathematics, Presidency University, Kolkata, India\\[10pt]
\fontsize{10}{13}\usefont{T1}{ppl}{m}{it} To Mr. Virat Kohli, whose passion, discipline and relentless pursuit of excellence have been a constant inspiration.}

\begin{abstract}
Let $G$ be a finite group and $Sub(G)$ denote the number of subgroups of $G$, including the trivial subgroup and $G$ itself. A positive integer $n$ is called a \emph{cyclic enforcing number} (respectively, \emph{abelian enforcing number}, \emph{nilpotent enforcing number}) if $Sub(G)=n$ implies that $G$ is cyclic (respectively, abelian, nilpotent). In this paper we prove that the sets of all cyclic, abelian, and nilpotent enforcing numbers are finite, and we determine these sets completely for the cyclic and abelian cases, while providing partial classification for the nilpotent case.
\end{abstract}


\end{frontmatter}

\section{Introduction}\label{intro}
The problem of classifying finite groups by the number of their subgroups has a long history, dating back to Miller’s work in 1939 \cite{miller1,miller2,miller3,miller4,miller5}, where groups with at most $16$ subgroups were classified. Recently, Slattery \cite{slattery} and Betz \& Nash \cite{betz-nash} extended these results by classifying all abelian groups with at most $22$ subgroups and all nonabelian groups with at most $19$ subgroups. They later \cite{betz-nash-2} extended the classification of abelian groups up to $49$ subgroups. More recently, Das and Mandal \cite{das-mandal} studied the solvability of a group based on its subgroup count. The sequence counting the number of groups with a given subgroup count (for counts up to $19$) is recorded as OEIS A274847 \cite{oeis}.

Besides classification, the subgroup count plays a role in the study of various graphs defined on groups, such as the comaximal subgroup graph \cite{comaximal-1,comaximal-2,comaximal-3} and the difference subgroup graph \cite{labani-difference}. In the present paper we investigate a natural question raised in \cite{das-mandal} concerning so‑called \emph{enforcing numbers}. 

Before stating the problem, let us recall a few definitions from elementary finite group theory:

\begin{definition}\label{def:classes}
Let $G$ be a finite group.
\begin{enumerate}
    \item $G$ is \emph{solvable} if it has a series
    \[
    \{1\}=G_0 \trianglelefteq G_1 \trianglelefteq \cdots \trianglelefteq G_k=G
    \]
    in which each $G_{i}$ is normal in $G_{i+1}$ and every factor $G_{i+1}/G_i$ is abelian.

    \item $G$ is \emph{supersolvable} if it has a series
    \[
    \{1\}=G_0 \le G_1 \le \cdots \le G_k=G
    \]
    in which every $G_i$ is normal in $G$ and every factor $G_{i+1}/G_i$ is cyclic.

    \item $G$ is \emph{nilpotent} if it has a series
    \[
    \{1\}=G_0 \le G_1 \le \cdots \le G_k=G
    \]
    in which every $G_i$ is normal in $G$ and $G_{i+1}/G_i \le Z(G/G_i)$ for each $i$.
    Equivalently, $G$ is the direct product of its Sylow subgroups.
\end{enumerate}
For finite groups, these classes satisfy
\[
\text{cyclic} \Rightarrow \text{abelian} \Rightarrow \text{nilpotent} \Rightarrow \text{supersolvable} \Rightarrow \text{solvable}.
\]
\end{definition}

\begin{definition}\label{def-enforcing}
Let $\mathcal{P}$ be a group property (solvable, supersolvable, nilpotent, abelian, or cyclic). A positive integer $n$ is called a \emph{$\mathcal{P}$ enforcing number} if for every finite group $G$ the condition $Sub(G)=n$ implies that $G$ has property $\mathcal{P}$. The set of all $\mathcal{P}$ enforcing numbers is denoted by $\mathsf{Enf}(\mathcal{P})$, with the abbreviations
$\mathsf{Enf}(S),\; \mathsf{Enf}(SS),\; \mathsf{Enf}(N),\; \mathsf{Enf}(A),\; \mathsf{Enf}(C)$ for solvable, supersolvable, nilpotent, abelian, and cyclic, respectively.
\end{definition}

It is worth noting that an analogous concept of $\mathcal{P}$ \emph{numbers} (with respect to order of a group) can be found in \cite{nilpotent-number}. It is immediate from the definition that
$$\mathsf{Enf}(C)\subseteq\mathsf{Enf}(A)\subseteq\mathsf{Enf}(N)\subseteq\mathsf{Enf}(SS)\subseteq\mathsf{Enf}(S),$$
and it was shown in \cite{das-mandal} that each inclusion is proper. Moreover, from the classification of Betz and Nash \cite{betz-nash} one can extract the following inclusions:
\begin{align*}
\{1,2,3,4,7,9,13\} \subseteq \mathsf{Enf}(C), \quad 
\{1,2,3,4,5,7,9,13\} \subseteq \mathsf{Enf}(A),\\
 \{1,2,3,4,5,7,9,11,13,17\} \subseteq \mathsf{Enf}(N). ~~~~~~~~~~~~~~~~~~~~~~~
\end{align*}
Two natural questions arise:
\begin{enumerate}
\item Are the sets $\mathsf{Enf}(C)$, $\mathsf{Enf}(A)$, $\mathsf{Enf}(N)$ finite?
\item Can we describe their elements completely?
\end{enumerate}
In this paper we answer both questions affirmatively for the cyclic and abelian cases, and we prove finiteness and give an almost complete description for the nilpotent case.

We begin with two elementary observations that will be used repeatedly.
\begin{enumerate}
\item If $G$ and $H$ are groups with $\gcd(|G|,|H|)=1$, then
$Sub(G\times H)=Sub(G)\cdot Sub(H).$ Indeed, every subgroup $L$ of $G\times H$ is the product of its projections $L_1\leq G$ and $L_2\leq H$. Clearly $L\leq L_1\times L_2$. Conversely, let $(g,h)\in L$. By the Chinese remainder theorem there is an integer $e$ with $e\equiv 1 \pmod{|G|}$ and $e\equiv 0 \pmod{|H|}$. Then $(g,h)^e=(g,1)\in L$, so $L_1\times\{1\}\leq L$. Similarly, $\{1\}\times L_2\leq L$, and hence $L=L_1\times L_2$. Thus $L\mapsto(L_1,L_2)$ is a bijection between the subgroups of $G\times H$ and the pairs of subgroups of $G$ and $H$.
\item If $n$ is \emph{not} a $\mathcal{P}$ enforcing number, then no multiple of $n$ is a $\mathcal{P}$ enforcing number. Equivalently, every divisor of a $\mathcal{P}$ enforcing number is again $\mathcal{P}$ enforcing. Indeed, let $G$ be a non-$\mathcal{P}$ group with $Sub(G)=n$, let $k\geq 1$, and let $p$ be a prime not dividing $|G|$. The cyclic group $\mathbb{Z}_{p^{k-1}}$ has exactly $k$ subgroups, one of each order $p^i$ with $0\leq i\leq k-1$. So by the first observation, $H=G\times\mathbb{Z}_{p^{k-1}}$ satisfies $Sub(H)=nk$. Since each of the properties in Definition \ref{def-enforcing} is inherited by subgroups and $G\le H$, the group $H$ is also non-$\mathcal{P}$.
\end{enumerate}

\section{Cyclic and abelian enforcing numbers}

Throughout, $D_n$ denotes the dihedral group of order $2n$, and $\tau(n)$ and $\sigma(n)$ denote the number and the sum of the positive divisors of $n$, respectively. We shall use the formula $Sub(D_n)=\tau(n)+\sigma(n)$; see \cite{cavior}.


\begin{lemma}\label{lem-next-prime}
The following are true:
\begin{enumerate}
    \item $\mathsf{Enf}(C)\cap\{1,\dots,13\}=\{1,2,3,4,7,9,13\}$. 
    \item $\mathsf{Enf}(A)\cap\{1,\dots,13\}=\{1,2,3,4,5,7,9,13\}$.
    \item Let $\alpha$ be the smallest element of $\mathsf{Enf}(C)$ (respectively, $\mathsf{Enf}(A)$) greater than $13$, if such an element exists. Then $\alpha$ is prime.
\end{enumerate}
\end{lemma}
\begin{proof}
The inclusions $\supseteq$ of (1) and (2) were noted in Section \ref{intro}. For the reverse inclusions, we exhibit for each remaining integer $m\leq 13$ a group with exactly $m$ subgroups that lacks the relevant property.

The abelian, non-cyclic group $\mathbb{Z}_2\times\mathbb{Z}_2$ has $5$ subgroups, so $5\notin\mathsf{Enf}(C)$. Next, $Sub(D_3)=6$, $Sub(D_5)=8$,  $Sub(D_4)=10$ (computed by the formula above) and $Sub(Q_{16})=11$ (computed using GAP \cite{GAP4}, see Appendix for a sample code). Also, $Sub(S_3\times\mathbb{Z}_5)=6\cdot 2=12$ by the first observation in Section \ref{intro}. 

All of these groups are nonabelian, hence non-cyclic. Thus $6,8,10,11,12\notin\mathsf{Enf}(A)$. Since $\mathsf{Enf}(C)\subseteq\mathsf{Enf}(A)$, also $6,8,10,11,12\notin\mathsf{Enf}(C)$.

For (3), we prove it for $\mathsf{Enf}(A)$. Since $\mathsf{Enf}(C)\subseteq \mathsf{Enf}(A)$ and all groups used below are nonabelian, hence non-cyclic, the same proof works for $\mathsf{Enf}(C)$.

Suppose $\alpha$ were composite, say $\alpha=ab$ with $1<a,b<\alpha$. By the second observation in Section \ref{intro}, $a$ and $b$ are abelian enforcing numbers. By the minimality of $\alpha$, they are at most $13$. So by (2), both $a$ and $b$ belong to $\{2,3,4,5,7,9,13\}$. Hence the possible values of $\alpha$ are $$\{14, 15, 16, 18, 20, 21, 25, 26, 27, 28, 35, 36, 39, 45, 49, 52, 63, 65, 81, 91, 117, 169\}.$$ 

Of these, the numbers $20, 21, 25, 26, 27, 28, 35, 36, 39, 45, 49, 52$ are subgroup counts of some non-nilpotent, hence non-abelian, groups listed in Table \ref{non-nilpotent-table}. 
Again, as $6,8 \not\in \mathsf{Enf}(A)$ (from (2)) and $21,27,39 \not\in \mathsf{Enf}(A)$ (from Table \ref{non-nilpotent-table}), their multiples $16,18,63,81,117$ are ruled out by the second observation in Section \ref{intro}. So we are left with the following possibilities for $\alpha$: 
$$\{14, 15, 65, 91, 169\}.$$ These are also ruled out by the following subgroup counts:

\begin{table}[h]
    \centering
    \begin{tabular}{|c|c|c|}
      \hline  Group ID & Group & $Sub(G)$\\ \hline
         (22,1) & $D_{11}$ & $14$\\ \hline
         (24,3) & $SL(2,3)$ & $15$\\ \hline
         (100,3) & $\mathbb{Z}_{25}\rtimes \mathbb{Z}_4$ & $65$\\ \hline
         (96,3) & $((\mathbb{Z}_4\times \mathbb{Z}_2)\rtimes \mathbb{Z}_4)\rtimes \mathbb{Z}_3$ & $91$\\ \hline
         (64,252) & $\mathbb{Z}_{2}\times \mathbb{Z}_2\times Q_{16}$ & $169$\\ \hline
    \end{tabular}
    \caption{Non-abelian groups with $Sub(G)=14,15,65,91,169$}
    \label{Sub(G)=14,15,65,91,169}
\end{table}
Hence $\alpha$ cannot be composite.
\end{proof}

\begin{lemma}[{\cite[Theorem B]{min-no-of-sg}}]\label{lem-3n-1}
For $n\ge5$ there exists a nonabelian $2$-group
$$M_{2^n}=\langle a,b\mid a^{2^{n-1}}=1,\; b^{2}=1,\; bab^{-1}=a^{1+2^{n-2}}\rangle$$
of order $2^{n}$ with $Sub(M_{2^n})=3n-1$.
\end{lemma}

The following construction gives semidirect products whose subgroup count is a linear function in $n$.

\begin{lemma}\label{lem-3n+p2+p+1}
Let $p$ be an odd prime and $n\ge1$. Let
$$G=\langle a,b\mid a^{p^{2}}=1,\; b^{2^{n}}=1,\; b^{-1}ab=a^{-1}\rangle
\cong\mathbb{Z}_{p^{2}}\rtimes\mathbb{Z}_{2^{n}}.$$
Then $G$ is non-nilpotent and $Sub(G)=3n+p^{2}+p+1$. In particular,
$$Sub(\mathbb{Z}_9\rtimes\mathbb{Z}_{2^n})=3n+13,\quad 
Sub(\mathbb{Z}_{25}\rtimes\mathbb{Z}_{2^{n}})=3n+31,\quad
Sub(\mathbb{Z}_{49}\rtimes\mathbb{Z}_{2^{n}})=3n+57.
$$
\end{lemma}
\begin{proof}
This is a semidirect product of the cyclic normal subgroup $A=\langle a\rangle$ and the cyclic subgroup $B=\langle b\rangle$, and its order is $p^2\cdot 2^n$. Since $p$ is odd, inversion is an automorphism of $A$ of order $2$. So the kernel of the action of $B$ on $A$ is $\langle b^2\rangle$. As $b^2$ commutes with both $a$ and $b$, we have $\langle b^2\rangle\leq Z(G)$.

We first show that $N_G(B)=B$. Every element of $G$ has the form $b^ja^i$. Since $b^j$ normalizes $B$, such an element normalizes $B$ if and only if $a^i$ does. Suppose $a^i$ normalizes $B$. Since $a^ib=ba^{-i}$, we get $a^iba^{-i}=ba^{-2i}\in B$. Hence $a^{-2i}\in A\cap B=\{1\}$, and as $p$ is odd, $a^i=1$. Thus $N_G(B)=B$. In particular, $B$ is a non-normal Sylow $2$-subgroup of $G$, so $G$ is not nilpotent.

We now classify all subgroups of $G$ according to their intersection with $A$ and their image in $G/A\cong\mathbb{Z}_{2^n}$.

Since $A$ is cyclic, it has exactly three subgroups. Let $H$ be a subgroup of order $2^d$ ($1 \leq d \leq n$). Such a subgroup satisfies $H \cap A = \{1\}$, so $H$ maps isomorphically onto a subgroup of $G/A \cong \mathbb{Z}_{2^n}$.
\begin{itemize}
    \item For $1 \leq d \le n-1$: The preimage in $G$ of the unique subgroup of order $2^d$ in $G/A$ is $A\langle b^{2^{n-d}}\rangle$, and it contains every subgroup of order $2^d$ of $G$ (since the image of such a subgroup in $G/A$ is that unique subgroup). Since $2^{n-d}$ is even, $b^{2^{n-d}}\in\langle b^2\rangle\le Z(G)$. So this preimage is $A\times\langle b^{2^{n-d}}\rangle$, which is cyclic of order $p^2\cdot 2^d$ because $\gcd(p^2,2^d)=1$. In a cyclic group, there is exactly one subgroup of each order. Hence, there is exactly one subgroup of order $2^d$ for each $d=1,\dots,n-1$.
    \item For $d = n$: The Sylow $2$-subgroups are cyclic of order $2^n$. Their number is the index of the normalizer of $B$ in $G$, i.e., $[G:N_G(B)]=[G:B] = p^2$ distinct Sylow $2$-subgroups.
\end{itemize}

Let $K$ be a subgroup of order $p \cdot 2^d$ ($1 \le d \le n$). Since $[K:K\cap A]=|KA/A|$ is a power of $2$, we have $|K\cap A|=p$. So $K$ contains the unique subgroup $\langle a^p\rangle$ of order $p$. Then $K/\langle a^p \rangle$ is a subgroup of $G/\langle a^p \rangle$ of order $2^d$. Conversely, the preimage of any such subgroup has order $p\cdot 2^d$. 

The group $G/\langle a^p \rangle$ is itself a semidirect product $\mathbb{Z}_p \rtimes \mathbb{Z}_{2^n}$ with inversion action, of order $p \cdot 2^n$. So the arguments above apply to it with $p$ in place of $p^2$.
\begin{itemize}
    \item For $1 \leq d \le n-1$: There is exactly one subgroup of order $2^d$ in $G/\langle a^p \rangle$, hence one subgroup of order $p \cdot 2^d$ in $G$.
    \item For $d = n$: The Sylow $2$-subgroups of $G/\langle a^p\rangle$ are cyclic of order $2^n$. By the same normalizer argument as above, the image of $B$ is self-normalizing in $G/\langle a^p\rangle$, so there are $p$ of them. Thus there are $p$ subgroups of order $p\cdot 2^n$ in $G$.
\end{itemize}
Let $L$ be a subgroup of order $p^2 \cdot 2^d$ ($1 \le d \le n-1$). These subgroups contain $A$ and they correspond bijectively to subgroups of $G/A \cong \mathbb{Z}_{2^n}$. Thus, for each $d = 1,\dots,n-1$, there is exactly one subgroup of order $p^2 \cdot 2^d$.

Finally, the subgroups $\{1\}$, $\langle a^p\rangle$, $A$ and $G$ are not included in the counts above. Adding all these subgroups, we get:
$$Sub(G) = 1 + (n-1) + p^2 + 1 + (n-1) + p + 1 + (n-1) + 1= 3n + p^2+p+1.$$
\end{proof}
\begin{remark}
    The families of groups mentioned in Lemma \ref{lem-3n+p2+p+1} and Lemma \ref{lem-3n+59} are particular cases of metacyclic groups $G(m,n,r)$ (See \cite{calhoun}), namely $G(p^2,2^n,-1)$ and $G(25,2^n,7)$, respectively. Hence their subgroup counts are special cases of Calhoun's counting theorem \cite{calhoun}. They can also be derived from Yang's description of the subgroups of arbitrary finite metacyclic groups \cite[Proposition 3.1 and Theorem 3.2]{yang}. We have preferred to count the subgroups explicitly to make the article self-contained. The novelty here lies only in the choice of these specializations: their subgroup counts are linear in $n$ and together cover all sufficiently large integers in the required congruence classes modulo $3$. 
\end{remark}

We can now determine the set of cyclic enforcing numbers completely.

\begin{theorem}\label{thm-cyclic-enforcing}
$\mathsf{Enf}(C)$ is finite and $\mathsf{Enf}(C)=\{1,2,3,4,7,9,13\}$.
\end{theorem}
\begin{proof}
By Lemma \ref{lem-next-prime}(1), it suffices to show that $\mathsf{Enf}(C)$ has no element greater than $13$. Assume the contrary, and let $\alpha$ be the smallest element of $\mathsf{Enf}(C)$ with $\alpha>13$. By Lemma \ref{lem-next-prime}(3), $\alpha$ is prime. In particular, $\alpha\not\equiv 0\pmod 3$.

If $\alpha\equiv 2\pmod 3$, then $\alpha=3n-1$ with $n=(\alpha+1)/3\geq 5$. By Lemma \ref{lem-3n-1}, the non-cyclic group $M_{2^n}$ has $\alpha$ subgroups, which is impossible. Hence $\alpha\equiv 1\pmod 3$, and since $\alpha$ is prime, $\alpha\geq 19$. So $\alpha=3n+13$ with $n=(\alpha-13)/3\ge 2$. By Lemma \ref{lem-3n+p2+p+1} with $p=3$, the non-cyclic group $\mathbb{Z}_9\rtimes\mathbb{Z}_{2^n}$ has $\alpha$ subgroups, again a contradiction.

Hence no $\alpha>13$ exists in $\mathrm{Enf}(C)$.
\end{proof}

The same argument applied to abelian groups yields the analogous result.

\begin{theorem}\label{thm-abelian-enforcing}
$\mathsf{Enf}(A)$ is finite and $\mathsf{Enf}(A)=\{1,2,3,4,5,7,9,13\}$.
\end{theorem}
\begin{proof}
By Lemma \ref{lem-next-prime}(2), it suffices to show that $\mathsf{Enf}(A)$ has no element greater than $13$. Assume the contrary, and let $\alpha$ be the smallest such element. Lemma \ref{lem-next-prime}(3) was proved for $\mathsf{Enf}(A)$ as well as for $\mathsf{Enf}(C)$, so $\alpha$ is a prime greater than $13$. The groups $M_{2^n}$ and $\mathbb{Z}_9\rtimes\mathbb{Z}_{2^n}$ used in the proof of Theorem \ref{thm-cyclic-enforcing} are non-abelian. Hence the same argument shows that $\alpha\notin\mathsf{Enf}(A)$, a contradiction.
\end{proof}

\section{Nilpotent enforcing numbers}

For nilpotent enforcing numbers we first establish a similar family of non-nilpotent groups. The main finiteness proof relies on constructing infinite families of non-nilpotent semidirect products whose subgroup numbers are linear functions of the exponent of a cyclic Sylow subgroup. These families eliminate all sufficiently large integers in each congruence class modulo three.

\begin{lemma}\label{lem-3n+59}
For $n\ge2$ let
$$G=\langle a,b\mid a^{25}=1,\; b^{2^{n}}=1,\; b^{-1}ab=a^{7}\rangle
\cong\mathbb{Z}_{25}\rtimes\mathbb{Z}_{2^{n}}.$$
Then $G$ is non-nilpotent and $Sub(G)=3n+59$.
\end{lemma}
\begin{proof}
We classify all subgroups of $G$ according to their intersection with the normal subgroup $A=\langle a \rangle \cong \mathbb{Z}_{25}$. Let $H \leq G$ and set $K = H \cap A$. Then $K$ is one of $\{1\},\langle a^{5} \rangle$ or $A$. Moreover, as $H/K$ is isomorphic to a subgroup of $G/A \cong \mathbb{Z}_{2^{n}}$ via the canonical projection, we have $|H| = |K| \cdot 2^{d}$ for some $0 \le d \leq n$.

Put $B=\langle b\rangle$ and $B_1=\langle b^2\rangle$. Since $7^2=49\equiv -1 \pmod{25}$, we have $b^{-2}ab^2=a^{-1}$, so $b^2$ acts on $A$ by inversion. We claim that $N_G(B_1)=B$. Every element of $G$ has the form $b^ja^i$, and $b^j$ normalizes $B_1$. So it suffices to show that $a^i$ normalizes $B_1$ only if $a^i=1$. Suppose $a^i$ normalizes $B_1$. Since $a^ib^2=b^2a^{-i}$, we get $a^ib^2a^{-i}=b^2a^{-2i}\in B_1$. Hence $a^{-2i}\in A\cap B_1=\{1\}$, and as $25$ is odd, $a^i=1$. This proves the claim. Since $B_1$ is characteristic in $B$, we also have $N_G(B)\leq N_G(B_1)=B$, so $N_G(B)=B$. Consequently, $G$ has exactly $[G:B]=25$ Sylow $2$-subgroups, all cyclic of order $2^n$ and conjugate to $B$. Moreover, $B_1$ has exactly $[G:B]=25$ conjugates. In particular, the Sylow $2$-subgroups are not normal, so $G$ is not nilpotent.

\begin{enumerate}
    \item Subgroups with $K = A$: These are exactly the subgroups containing $A$. They correspond bijectively to subgroups of $G/A \cong \mathbb{Z}_{2^{n}}$, hence there are $n+1$ such subgroups (including $A$ and the whole group).
    \item Subgroups with $K = \{1\}$: Such $H$ are $2$-subgroups of $G$. Let $N_{1}(d)$ be the number of subgroups of order $2^{d}$ ($1 \le d \le n$).  Note that the kernel of the action is the subgroup of $\langle b \rangle$ that acts trivially on $A$. As $b^{-1}ab=a^7$ and $7$ has order $4$ modulo $25$, the element $b^4$ is the smallest positive power of $b$ that acts trivially. Thus the kernel of the action of $\langle b \rangle$ on $A$ is $K_{0} = \langle b^{4} \rangle$, a cyclic group of order $2^{n-2}$. As $K_0$ commutes with elements of $\langle a \rangle$ (since the action is trivial) and also with elements of $\langle b \rangle$, we have $K_0\subseteq Z(G)$. Every subgroup of order $2^d$ lies in some Sylow $2$-subgroup, which is a conjugate $gBg^{-1}$ of $B$. Consequently:
    \begin{itemize}
    \item For $1 \leq d \leq n-2$: Since $K_0$ is central, $K_0=gK_0g^{-1}\le gBg^{-1}$ for every $g\in G$. So $K_0$ lies in every Sylow $2$-subgroup. A cyclic group has exactly one subgroup of each order, so the unique subgroup of order $2^d$ in any Sylow $2$-subgroup is the unique subgroup of order $2^d$ of $K_0$. Hence $N_1(d)=1$.
    \item For $d = n-1$ and $d=n$: The subgroups of order $2^n$ are the $25$ Sylow $2$-subgroups, so $N_1(n)=25$. A subgroup of order $2^{n-1}$ is the unique subgroup of that order in a conjugate $gBg^{-1}$, namely $gB_1g^{-1}$. So the subgroups of order $2^{n-1}$ are exactly the conjugates of $B_1$, and there are $25$ of them. Thus $N_1(n-1)=25$.
    \end{itemize}
    Thus, summing over $d$, we get
    $$\sum_{d=1}^{n} N_{1}(d) = (n-2)\cdot 1 + 25 + 25 = n+48 \quad (n\ge 2).$$
    \item Subgroups with $K = \langle a^{5} \rangle$: These subgroups have order $5\cdot 2^{d}$. Let $N_{2}(d)$ be their number. Since $G/\langle a^{5} \rangle\cong \mathbb{Z}_5\rtimes \mathbb{Z}_{2^n}$, with the induced action still of order $4$, the number $N_{2}(d)$ equals the number of subgroups of order $2^d$ in this quotient (if $H\cap A=\langle a^5\rangle$, then $H/\langle a^5\rangle$ has order $2^d$; conversely, the preimage of a subgroup of order $2^d$ meets $A$ exactly in $\langle a^5\rangle$).
    In $G/\langle a^{5} \rangle$, the kernel of the action on its normal subgroup of order $5$ is again of order $2^{n-2}$. The image of $b^2$ again acts by inversion, since $7^2\equiv -1 \pmod 5$. So the argument above applies verbatim with $25$ replaced by $5$. In $G/\langle a^5\rangle$, the normalizer of the image of $B_1$ is the image of $B$, so the image of $B_1$ has exactly 5 conjugates, and there are $5$ Sylow $2$-subgroups. A completely analogous counting yields:
    \begin{itemize}
        \item For $1 \leq d \leq n-2$, $N_2(d)=1$.
        \item For $d=n-1$ and $d=n$, $N_2(n-1)=5$ and $N_2(n)=5$.
    \end{itemize}
    Hence
    $$\sum_{d=1}^{n} N_{2}(d) = (n-2)\cdot 1 + 5 + 5 = n+8 \quad (n\ge 2).$$
    \item Remaining subgroups: The trivial subgroup and the subgroup $\langle a^{5} \rangle$ of order $5$ are not included in any of the previous counts. Note that the subgroup $A$ and $G$ itself are included in the $n+1$ subgroups containing $A$.
\end{enumerate}
Adding all of them, we get 
    $$Sub(G)=1 + 1 + (n+48) + (n+8) + (n+1)=3n+59.$$
\end{proof}

Combining the previous lemmas, we obtain the finiteness of $\mathsf{Enf}(N)$.

\begin{theorem}\label{thm-nilpotent-finite}
The set $\mathsf{Enf}(N)$ is finite. More precisely, $\mathsf{Enf}(N)\subseteq\{1,2,\dots,59\}$.
\end{theorem}
\begin{proof}
From Lemma~\ref{lem-3n+p2+p+1} and Lemma~\ref{lem-3n+59} we have:
\begin{itemize}
\item If $n>13$ and $n\equiv1\pmod3$, then $n\notin\mathsf{Enf}(N)$.
\item If $n>57$ and $n\equiv0\pmod3$, then $n\notin\mathsf{Enf}(N)$.
\item If $n>62$ and $n\equiv2\pmod3$, then $n\notin\mathsf{Enf}(N)$.
\end{itemize}
Moreover, if $G=D_{28}$, the dihedral group of order $56$, then $Sub(G)=62$.
Thus any integer $n>59$ cannot belong to $\mathsf{Enf}(N)$.
\end{proof}

\begin{table}
    \centering
    \small
    \begin{tabular}{|c|c|c||c|c|c|}
      \hline
      $Sub(G)$ & $G$ & Small Groups & $Sub(G)$ & $G$ & Small Groups \\
       &  & Library IDs &  &  & Library IDs \\\hline \hline
      $20$ & $D_{17}$ & (34,1) & $40$ & $D_{22}$ & (44,3) \\ \hline
      $21$ & $Q_8\rtimes \mathbb{Z}_9$ & (72,3) & $41$ & $\mathbb{Z}_2\times SL(2,3)$ & (48,32) \\ \hline
      $22$ & $D_{10}$ & (20,4) & $42$ & $\mathbb{Z}_4\times A_4$ & (48,31) \\ \hline
      $23$ & \textcolor{blue}{$\mathsf{Enf}(N)^*$} & \textcolor{blue}{Proved \cite{das-mandal}} & $43$ & $\mathbb{Z}_{25}\rtimes\mathbb{Z}_{16}$ & (400,1) \\ \hline
      $24$ & $\mathbb{Z}_5\rtimes Q_8$ & (40,4) & $44$ & $D_{27}$ & (54,1) \\ \hline
      $25$ & $\mathbb{Z}_9\rtimes\mathbb{Z}_{16}$ & (144,1) & $45$ & $D_{18}$ & (36,4) \\ \hline
      $26$ & $\mathbb{Z}_4\times S_3$ & (24,5) & $46$ & $D_{26}$ & (52,4) \\ \hline
      $27$ & $Q_8\rtimes \mathbb{Z}_{27}$ & (216,3) & $47$ & \textcolor{red}{$\mathsf{Enf}(N)^*$} & \textcolor{red}{Open} \\ \hline
      $28$ & $D_{14}$ & (28,3) & $48$ & $D_{20}$ & (40,6) \\ \hline
      $29$ & \textcolor{red}{$\mathsf{Enf}(N)^*$} & \textcolor{red}{Open} & $49$ & $\mathbb{Z}_{25}\rtimes \mathbb{Z}_{64}$ & (1600,1) \\ \hline
      $30$ & $S_4$ & (24,12) & $50$ & $D_{47}$ & (94,1) \\ \hline
      $31$ & $\mathbb{Z}_9\rtimes\mathbb{Z}_{64}$ & (576,1) & $51$ & $(\mathbb{Z}_4\times \mathbb{Z}_4)\rtimes \mathbb{Z}_9$ & (144,3) \\ \hline
      $32$ & $D_{29}$ & (58,1) & $52$ & $D_{33}$ & (66,3) \\ \hline
      $33$ & $Q_8\rtimes \mathbb{Z}_{81}$ & (648,3) & $53$ & $((\mathbb{Z}_8\times \mathbb{Z}_2)\rtimes \mathbb{Z}_2)\rtimes \mathbb{Z}_3$ & (96,74) \\ \hline
      $34$ & $D_{12}$ & (24,6) & $54$ & $\mathbb{Z}_2\times \mathbb{Z}_2\times S_3$ & (24,14) \\ \hline
      $35$ & $SL(2,3)\cdot \mathbb{Z}_2$ & (48,28) & $55$ & $GL(2,3)$ & (48,29) \\ \hline
      $36$ & $D_{21}$ & (42,5) & $56$ & $D_{53}$ & (106,1) \\ \hline
      $37$ & $\mathbb{Z}_{25}\rtimes\mathbb{Z}_{4}$ & (100,1) & $57$ & $(\mathbb{Z}_9\rtimes \mathbb{Z}_4)\times \mathbb{Z}_{25}$ & (900,1) \\ \hline
      $38$ & $\mathbb{Z}_{11}\rtimes\mathbb{Z}_{10}$ & (110,1) & $58$ & $D_{34}$ & (68,4) \\ \hline
      $39$ & $Q_8\rtimes \mathbb{Z}_{243}$ & (1944,3) & $59$ & $A_5$ & (60,5) \\ \hline
    \end{tabular}
    \vspace{.2cm}
    
    $^*$ no such group exists for $23$ \cite{das-mandal}, and none is known for $29$ and $47$
    \caption{Non-nilpotent groups with $20\leq Sub(G)\leq 59$}
    \label{non-nilpotent-table}
\end{table}

\begin{remark}\label{rem-corrected-conjecture}
It was conjectured in Figure~1 of \cite{das-mandal} that $33,39,49,61,67\in\mathsf{Enf}(N)$. Using Lemma~\ref{lem-3n+p2+p+1} we have
$Sub(\mathbb{Z}_{25}\rtimes\mathbb{Z}_{2^{6}})= 49,~
Sub(\mathbb{Z}_{25}\rtimes\mathbb{Z}_{2^{10}})= 61,~
Sub(\mathbb{Z}_{25}\rtimes\mathbb{Z}_{2^{12}})= 67$. Also one can check using \cite{GAP4} that $Sub(Q_8\rtimes \mathbb{Z}_{81})=33$ (Small Groups Library ID: $(648,3)$) and $Sub(Q_8\rtimes \mathbb{Z}_{243})=39$ (Small Groups Library ID: $(1944,3)$). So none of these numbers is a nilpotent enforcing number.
\end{remark}

\begin{remark}\label{rem-known-nilpotent}
From the classification of groups with $Sub(G)<19$ \cite{betz-nash} we know that
$1,2,3,4,5,7,9,11,13,17\in\mathsf{Enf}(N)$. It is also proved in \cite{das-mandal} that $23\in\mathsf{Enf}(N)$. Consequently, from Figure~1 of \cite{das-mandal}, we have
$\mathsf{Enf}(N)\subseteq\{1,2,3,4,5,7,9,11,13,17,23,29,47\}$.
Whether the numbers $29,47$ belong to $\mathsf{Enf}(N)$ remains open. We provide a list of numbers which are not nilpotent-enforcing $\leq 59$ along with a certificate, i.e., an example of a non-nilpotent group in Table \ref{non-nilpotent-table}.
\end{remark}

\begin{remark}
    It is to be noted that $Sub(Q_8\rtimes\mathbb{Z}_{3^{8}})=57$ (a generator acts on $Q_8$ by an automorphism of order $3$), $Sub((\mathbb{Z}_3\times \mathbb{Z}_3)\rtimes \mathbb{Z}_{64})=62$ (Small Groups Library ID (576,947)) and $Sub((\mathbb{Z}_2\times \mathbb{Z}_2)\rtimes \mathbb{Z}_{3^{12}})=65$ (a generator acts by an element of order $3$ of $\mathrm{GL}(2,2)$). Thus $57,62,65 \not\in \mathsf{Enf}(SS)$; however they were conjectured to be so in \cite{das-mandal}.
\end{remark}

\section{Conclusion and Open Issues}
In this paper, we established the finiteness of $\mathsf{Enf}(C)$, $\mathsf{Enf}(A)$ and $\mathsf{Enf}(N)$. While the precise membership of $\mathsf{Enf}(N)$ is still open (Remark~\ref{rem-known-nilpotent}), in a sequel paper, we prove that $\mathsf{Enf}(SS)$ and $\mathsf{Enf}(S)$ are finite.


\section*{Acknowledgement and Declarations}
The author is thankful to Arnab Mandal for fruitful discussions related to this work. The author acknowledges the funding of DST-FIST grant $SR/FST/MS-I/2019/41$, Govt. of India. The author has no competing interests to declare that are relevant to the content of this article and has no relevant financial or non-financial interests to disclose. The author also declares that there is no associated data.

\section*{Appendix: GAP codes.}
For any group $G$ with Small Groups Library ID $(n,l)$, the following evaluates its number of subgroups $Sub(G)$:
\begin{verbatim}
   NrSubgroups := G -> Sum(ConjugacyClassesSubgroups(G), Size);;
   G := SmallGroup(n, l);;
   Print(n, " ", l, " ", StructureDescription(G), " ", NrSubgroups(G), "\n");
\end{verbatim}

\end{document}